\documentclass[11pt,letterpaper]{amsart}
\usepackage[T1]{fontenc}
\usepackage{lmodern,mathtools,amssymb,microtype,xcolor}
\usepackage[hmargin=1.04in,vmargin=1in,headheight=14pt]{geometry}
\definecolor{ink}{RGB}{24,65,103}
\usepackage[colorlinks=true,linkcolor=ink,citecolor=ink,urlcolor=ink,pdftitle={The Sharp Logarithmic Loss In Parabola Decoupling}]{hyperref}
\newcommand{\R}{\mathbb R}
\newcommand{\Z}{\mathbb Z}
\newcommand{\1}{\mathbf 1}
\newcommand{\cW}{\mathcal W}
\DeclareMathOperator{\supp}{supp}
\DeclareMathOperator{\dist}{dist}
\newtheorem{theorem}{Theorem}[section]
\newtheorem{proposition}[theorem]{Proposition}
\newtheorem{lemma}[theorem]{Lemma}
\numberwithin{equation}{section}
\allowdisplaybreaks[2]
\title[The sharp logarithmic loss in parabola decoupling]{The sharp logarithmic loss in parabola decoupling}
\date{}
\begin{document}
\author{Jiahan Du}
\begin{abstract}
We prove the $\ell^2(L^6)$ decoupling inequality for the parabola
with loss $(\log N)^{1/6}$ for caps of dimensions
$N^{-1}\times N^{-2}$, sharpening the $O( (\log N)^C)$ bound of Guth, Maldague and Wang \cite{GMW} and the $O(\log N)$ bound of \cite{Du}.
An example by Bourgain shows that the exponent $1/6$ is optimal. The main step is to combine a new bilinear estimate with the weak $L^6$ estimate from \cite{Du}.
\end{abstract}
\maketitle

\section{Introduction}
Let $0<\delta<1/2$, $N=\delta^{-1}$, $L\ge1$ and $A_0>0$.
Let $\{c_\theta:\theta\in\Theta\}$ be a maximal $\delta$-separated
subset of $[0,1]$. We consider Schwartz functions $f_\theta$ on
$\R^2$ satisfying
\begin{equation}\label{supports}
 \supp\widehat f_\theta\subset
 \{(\xi,\eta):|\xi-c_\theta|\le L\delta,\quad
                         |\eta-\xi^2|\le A_0\delta^2\}.
\end{equation}
We use $X=(x,t)$ for physical space variables and
$\zeta=(\xi,\eta)$ for frequency space variables. We define
the Fourier transform by
\[
\widehat f(\xi,\eta)
=\int_{\mathbb R^2} f(x,t)e^{-2\pi i(x\xi+t\eta)}\,dx\,dt.
\]
All norms are on $\R^2$ unless specified otherwise.

\begin{theorem}\label{endpoint}
Every family satisfying \eqref{supports} obeys
\begin{equation}\label{goal}
 \left\|\sum_\theta f_\theta\right\|_6
 \lesssim_{L,A_0} (\log N)^{1/6}
 \left(\sum_\theta\|f_\theta\|_6^2\right)^{1/2}.
\end{equation}
Furthermore, the exponent $1/6$ is optimal.
\end{theorem}

The exponent $1/6$ is sharp by Bourgain's example
\cite[(2.50)]{Bourgain}. For integral $N$, take $c_{\theta_j}=j/N$
for $0\le j\le N$, set $f_{\theta_0}=0$, and take
\[
f_{\theta_j}(x,t)=\psi(x/N^2,t/N^2)e^{2\pi i(jx/N+j^2t/N^2)}
\]
for $1\le j\le N$, where $\widehat\psi$ is a nonzero nonnegative smooth
bump function supported in $B(0,\frac14\min\{1,A_0\})$. More generally, for $2\le q\le\infty$,
H\"older's inequality gives the sharp $\ell^q(L^6)$ decoupling
constant $O(N^{1/2-1/q}(\log N)^{1/6})$.

\subsection*{Related work}
Bourgain and Demeter \cite[Theorem~1.1]{BD} proved \eqref{goal}
with loss $O_\epsilon(N^\epsilon)$ for every $\epsilon>0$.
Guth, Maldague and Wang \cite[Theorem~1.1]{GMW} reduced this
to a power of $\log N$. In \cite[Theorem~1.1]{Du} we obtained
a constant bound for $2\le p<6$ and a loss of $O(\log N)$ at $p=6$.
For the sharp estimate for exponential sums on $\mathbb T^2$,
see \cite[Corollary~1.2]{DFGGL} and \cite[Theorem~1.2]{LY}.

For a sum $F=\sum_\theta f_\theta$ with its given decomposition,
write $A_p(F)=(\sum_\theta\|f_\theta\|_p^2)^{1/2}$.
Our starting point is the weak estimate \cite[Theorem~1.2]{Du}
\begin{equation}\label{duweak}
 \sup_{\alpha>0}\alpha^6
 \left|\left\{\left|\sum_\theta f_\theta\right|>\alpha\right\}\right|
 \lesssim A_\infty(F)^4 A_2(F)^2 .
\end{equation}
By Plancherel's theorem,
$\|F\|_2\lesssim A_2(F)$. By Cauchy--Schwarz,
$\|F\|_\infty\le\sqrt{\#\Theta}\,A_\infty(F)$.
Writing $U=A_\infty(F)$, we obtain from Chebyshev's inequality
and \eqref{duweak} that
\begin{align*}
 \|F\|_6^6
 &=6\int_0^{\sqrt{\#\Theta}\,U}\alpha^5
   |\{X:|F(X)|>\alpha\}|\,d\alpha\\
 &\lesssim A_2(F)^2\int_0^U\alpha^3\,d\alpha
 +U^4 A_2(F)^2\int_U^{\sqrt{\#\Theta}\,U}\frac{d\alpha}{\alpha}.
\end{align*}
Consequently,
\begin{equation}\label{oneheight}
 \|F\|_6^6\lesssim (\log\#\Theta)\,A_\infty(F)^4 A_2(F)^2.
\end{equation}
For any nonempty subfamily $\mathcal I\subseteq\Theta$, the same
argument gives \eqref{oneheight} for $F_{\mathcal I}=\sum_{\theta\in\mathcal I}f_\theta$
with $\log(2\#\mathcal I)$ in place of $\log\#\Theta$, since
$\|F_{\mathcal I}\|_\infty\le\sqrt{\#\mathcal I}\,A_\infty(F_{\mathcal I})$.
This form will be used in Appendix~\ref{counting}.

Since $\#\Theta\asymp N$, it remains to replace
$A_\infty(F)^4 A_2(F)^2$ by $A_6(F)^6$ without incurring
any additional logarithmic loss. We achieve this through an
amplitude decomposition and the following bilinear estimate.

\subsection*{A new bilinear estimate}
For convenience, we allow the centers $c_\theta$ to lie in $[0,4)$.
Indeed, if $f_\theta$ satisfies \eqref{supports}, then
$g_\theta(x,t)=f_\theta(x/4,t/16)$ satisfies the same support
condition with $c_\theta$ replaced by $c_\theta/4$ and $\delta$
replaced by $\delta/4$. Thus \eqref{duweak} and \eqref{oneheight}
continue to hold by a change of variables. We may always complete
a separated family to a maximal one by adjoining zero summands.

\begin{proposition}\label{mixedprop}
Let $I,J\subset[0,4)$ be intervals with $\dist(I,J)\ge1$.
For a family $(f_\theta)_{\theta\in\Theta}$ satisfying
\eqref{supports}, write
\[
 F=\sum_{c_\theta\in I}f_\theta,\qquad
 G=\sum_{c_\theta\in J}f_\theta.
\]
Suppose $0<a\le b$ and
\[
 A_\infty(F)\le a,\qquad A_\infty(G)\le b.
\]
Set
\[
 E=\max\{a^4A_2(F)^2,b^4A_2(G)^2\}.
\]
Then there exists an absolute constant $c>0$ such that
\begin{equation}\label{mixedtarget}
 \int_{\mathbb R^2}|FG|^3
 \lesssim_{L,A_0}
 \left(\frac{a}{b}\right)^c(\log N)E.
\end{equation}
\end{proposition}

To see the improvement over \eqref{oneheight}, observe that under
the hypotheses of Proposition~\ref{mixedprop}, Cauchy--Schwarz
and \eqref{oneheight} give
\begin{align*}
 \int_{\mathbb R^2}|FG|^3
 &\le \|F\|_6^3\|G\|_6^3\\
 &\lesssim (\log N)\,a^2b^2 A_2(F)A_2(G)\\
 &\le (\log N)E.
\end{align*}
Proposition~\ref{mixedprop} improves this bound by a factor of
$(a/b)^c$, which allows us to sum over dyadic amplitudes
without further logarithmic loss.

\section*{Acknowledgment}
The proof was obtained using ChatGPT 6.3 Astra. 

\section{Reduction to Bilinear Estimates}\label{angular}

We deduce Theorem~\ref{endpoint} from Proposition~\ref{mixedprop}. In this section we shall assume Proposition~\ref{mixedprop}, and use it to derive Theorem~\ref{endpoint}.

\subsection*{Summation over amplitudes}
Let $F,G$ now be as in Proposition~\ref{mixedprop}, without loss of generality we shall assume $A_6(F)=A_6(G)=1$.
We prove
\begin{equation}\label{sepgoal}
 \int |FG|^3\lesssim \log N .
\end{equation}
As in \cite[Section~5.2]{Du}, choose smooth compactly supported functions $\varphi,\psi$ equal
to one on $[-L,L]$ and $[-A_0-L^2,A_0+L^2]$, respectively. Set
\[
         \widehat{P_\theta u}(\xi,\eta)=
 \varphi\left(\frac{\xi-c_\theta}{\delta}\right)
 \psi\left(\frac{\eta-2c_\theta\xi+c_\theta^2}{\delta^2}\right)
 \widehat u(\xi,\eta).
\]
Then $P_\theta f_\theta=f_\theta$, and for every
$1\le p\le\infty$ and $u\in L^p(\mathbb R^2)$,
\[
 \|P_\theta u\|_p\lesssim_{L,A_0}\|u\|_p.
\]
Moreover, \(P_\theta u\) satisfies \eqref{supports} with $L$ and $A_0$ replaced by some larger constants.

We first consider \(F\). For each \(\theta\) with \(c_\theta\in I\) and \(f_\theta\not\equiv0\), set \(a_\theta=\|f_\theta\|_6\).
Decompose $f_\theta$ according to the ratio of $|f_\theta|$ and $a_\theta$. For $k\in\Z$, put
\[
 u_{\theta,k}=f_\theta\1_{\{2^{k-1}a_\theta<|f_\theta|\le 2^ka_\theta\}},
 \qquad F_k=\sum_{c_\theta\in I}P_\theta u_{\theta,k},\qquad
 E_k=2^{4k}\sum_{c_\theta\in I}\|u_{\theta,k}\|_2^2 .
\]
Each $u_{\theta,k}$ is bounded and compactly supported, so $P_\theta u_{\theta,k}$
is Schwartz. Moreover since \(\sum_k u_{\theta,k}=f_\theta\) in \(L^6\), $L^p$ boundedness of $P_\theta$ gives \(F=\sum_k F_k\) in \(L^6\). Recall we normalized $A_6(F)=1$, giving
\[
 A_\infty(F_k)\le  C2^k,\qquad 2^{4k} A_2(F_k)^2\lesssim E_k
\]
 and 
 \[
\begin{aligned}
\sum_k E_k
&=\sum_\theta\sum_k 2^{4k}\|u_{\theta,k}\|_2^2\\
&\le16\sum_\theta a_\theta^{-4}
\sum_k\|u_{\theta,k}\|_6^6\\
&=16\sum_\theta a_\theta^{-4}\|f_\theta\|_6^6\\
&=16\sum_\theta a_\theta^2\\
&=16.
\end{aligned}
\]
Similarly, for \(c_\theta\in J\), define \(a_\theta\) and \(u_{\theta,l}\) as above, omitting zero summands. Set
\[
G_l=\sum_{c_\theta\in J}P_\theta u_{\theta,l},
\qquad
B_l=2^{4l}\sum_{c_\theta\in J}\|u_{\theta,l}\|_2^2.
\]
Since \(A_6(G)=1\), the same argument gives \(G=\sum_l G_l\) in \(L^6\) and
\[
A_\infty(G_l)\le C2^l,\qquad
2^{4l}A_2(G_l)^2\lesssim B_l,\qquad
\sum_l B_l\le16.
\]
For each $k,l\in\mathbb Z$, applying Proposition~\ref{mixedprop}
to $F_k$ and $G_l$, interchanging the two sums if necessary, gives
\begin{equation}\label{globalgap}
 \int |F_kG_l|^3
 \lesssim (\log N)2^{-c|k-l|}(E_k+B_l).
\end{equation}

To sum \eqref{globalgap}, fix $0<\sigma<c$. Let $(u_k)$ be a nonnegative sequence. For any
$k_0\in\mathbb R$, H\"older's inequality gives
\begin{align*}
 \left(\sum_k u_k\right)^3
 &\le \left(\sum_k 2^{\sigma|k-k_0|}u_k^3\right)
 \left(\sum_k 2^{-\sigma|k-k_0|/2}\right)^2\\
 &\lesssim_\sigma \sum_k 2^{\sigma|k-k_0|}u_k^3\\
 &\le 2^{-\sigma k_0}\sum_k 2^{\sigma k}u_k^3
 +2^{\sigma k_0}\sum_k 2^{-\sigma k}u_k^3.
\end{align*}
Since this holds for any $k_0\in\mathbb R$, we obtain
\[
 \left(\sum_k u_k\right)^3
 \lesssim_\sigma
 \left(\sum_k 2^{\sigma k}u_k^3\right)^{1/2}
 \left(\sum_k 2^{-\sigma k}u_k^3\right)^{1/2}.
\]
Applying the preceding inequality, we obtain
\begin{align*}
 |F|^3
 &\le \left(\sum_k |F_k|\right)^3\lesssim_\sigma
 \left(\sum_k 2^{\sigma k}|F_k|^3\right)^{1/2}
 \left(\sum_k 2^{-\sigma k}|F_k|^3\right)^{1/2},
\end{align*}
and similarly
\begin{align*}
 |G|^3
 &\le \left(\sum_l |G_l|\right)^3\lesssim_\sigma
 \left(\sum_l 2^{\sigma l}|G_l|^3\right)^{1/2}
 \left(\sum_l 2^{-\sigma l}|G_l|^3\right)^{1/2}.
\end{align*}
Multiplying these two inequalities gives
\begin{align*}
 |FG|^3
 &\lesssim_\sigma
 \left(\sum_{k,l}2^{\sigma(k-l)}|F_kG_l|^3\right)^{1/2}
 \left(\sum_{k,l}2^{-\sigma(k-l)}|F_kG_l|^3\right)^{1/2}\\
 &\lesssim_\sigma
 \sum_{k,l}2^{\sigma|k-l|}|F_kG_l|^3.
\end{align*}
Integrating and applying \eqref{globalgap} gives
\begin{align*}
 \int |FG|^3
 &\lesssim_\sigma
 \sum_{k,l}2^{\sigma|k-l|}\int |F_kG_l|^3\\
 &\lesssim (\log N)
 \sum_{k,l}2^{-(c-\sigma)|k-l|}(E_k+B_l)\\
 &\lesssim (\log N)
 \left(\sum_k E_k+\sum_l B_l\right)\\
 &\lesssim \log N,
\end{align*}
since $\sigma<c$.

\subsection*{Summation over intervals}

We now deduce Theorem~\ref{endpoint} from \eqref{sepgoal},
following the argument in \cite[Sections~3.4--3.5]{Du}.
Let $f=\sum_\theta f_\theta$ be as in Theorem~\ref{endpoint}
and put $m_\theta=\|f_\theta\|_6^2$. Without loss of generality we may
assume that $\sum_\theta m_\theta=1$. For any interval $I$,
write
\[
 f_I=\sum_{c_\theta\in I}f_\theta,\qquad
 m_I=\sum_{c_\theta\in I}m_\theta.
\]

For $k\geq 0$, define $\mathcal I_k$ to be the collection of left closed right open dyadic intervals of length $2^{-k}$ contained in $[0,2)$. For every interval $I$ in $\mathcal I_{k+1}$, the unique interval in $\mathcal I_k$ containing $I$ is called its parent. Let $\cW$ be the collection of ordered pairs $(I,J)$ with $I,J\in\mathcal I_k$ for some $ k\geq 1$, and such that the parents of $I,J$ are adjacent and
\[
 |I|\le\dist(I,J)\le2|I|.
\]
Then
\[
 |f|^2=\sum_\theta|f_\theta|^2+
 \sum_{(I,J)\in\cW}f_I\overline{f_J}.
\]

For $j\in\Z$ such that $2^{-j}\geq 4L\delta$, put
\[
 \cW_j=\{(I,J)\in\cW:|I|=2^{-j}\},
 \qquad
 D_j=\sum_{(I,J)\in\cW_j}f_I\overline{f_J}.
\]
Define
\[
 D_{\mathrm{near}}
 =\sum_\theta|f_\theta|^2
 +\sum_{\substack{(I,J)\in\cW\\ |I|<4L\delta}}
 f_I\overline{f_J}.
\]
Then
\[
 |f|^2=D_{\mathrm{near}}+\sum_jD_j.
\]
For every product $f_\theta\overline{f_{\theta'}}$
appearing in $D_{\mathrm{near}}$, we have
$|c_\theta-c_{\theta'}|\le16L\delta$.
Since the $c_\theta$'s are $\delta$-separated, each $\theta$
is paired with only $O_L(1)$ indices $\theta'$. Thus
\[
 |D_{\mathrm{near}}|\lesssim\sum_\theta|f_\theta|^2,
 \qquad
 \|D_{\mathrm{near}}\|_3
 \lesssim\sum_\theta\|f_\theta\|_6^2=1.
\]

We first estimate each product appearing in $D_j$.
Fix $(I,J)\in\cW_j$, put $s=2^{-j}$ and let $c$ be the
left endpoint of $I\cup J$. We claim that
\begin{equation}\label{intervalpair}
 \|f_I\overline{f_J}\|_3
 \lesssim(\log N)^{1/3}\sqrt{m_I m_J}.
\end{equation}
For $c_\theta\in I\cup J$, define $g_\theta$ by
\[
 f_\theta(x,t)=e^{2\pi i(cx+c^2t)}
 g_\theta(s(x+2ct),s^2t).
\]
A direct computation shows that the functions
$g_\theta$ satisfy \eqref{supports} with centers
$(c_\theta-c)/s$ and $\delta$ replaced by $\delta/s$.
Moreover, the intervals $(I-c)/s$ and $(J-c)/s$ lie in
$[0,4)$ and are at distance at least one.

Writing $g_I=\sum_{c_\theta\in I}g_\theta$ and similarly
for $g_J$, we obtain from \eqref{sepgoal} 
\[
 \|g_I\overline{g_J}\|_3
 \lesssim(\log(Ns))^{1/3}A_6(g_I)A_6(g_J).
\]
Since
\[
 \|g_I\overline{g_J}\|_3=s\|f_I\overline{f_J}\|_3,\qquad
 A_6(g_I)=s^{1/2}\sqrt{m_I},\qquad
 A_6(g_J)=s^{1/2}\sqrt{m_J},
\]
this proves \eqref{intervalpair} after a direct substitution.

We next sum over $(I,J)\in\cW_j$ for fixed $j$.
Let $c_I$ be the midpoint of $I$. We have
\begin{equation}\label{intervalsupport}
 \supp\widehat{f_I\overline{f_J}}
 \subseteq\{(u,v):s/2\le|u|\le9s/2,\quad
                  |v-2c_Iu|\le Cs^2\}.
\end{equation}
Indeed, write $(u,v)=(\xi-\xi',\eta-\eta')$ with
$(\xi,\eta)\in\supp\widehat f_I$ and
$(\xi',\eta')\in\supp\widehat f_J$.
Since $s\le\dist(I,J)\le2s$ and $s\ge4L\delta$,
\[
 s/2\le s-2L\delta\le|\xi-\xi'|
 \le4s+2L\delta\le9s/2.
\]
Moreover, $|\xi-c_I|,|\xi'-c_I|\lesssim s$, so
\[
 |v-2c_Iu|
 \le |(\xi+\xi'-2c_I)(\xi-\xi')|+2A_0\delta^2
 \lesssim s^2.
\]

Choose smooth compactly supported functions $\varphi,\psi$
such that $\varphi=1$ on $\{1/2\le|u|\le9/2\}$,
$\varphi$ vanishes near zero and $\psi=1$ on $[-C,C]$.
Define
\[
 \widehat{P_Ig}(u,v)
 =\varphi(u/s)\psi((v-2c_Iu)/s^2)\widehat g(u,v).
\]
Then $P_I(f_I\overline{f_J})=f_I\overline{f_J}$ and
$||P_Ig||_\infty\lesssim||g||_\infty$ with a constant independent of $I$ or $s$. Consequently, by Plancherel and the triangle inequality, for arbitrary collection of Schwartz function $h_{IJ}$, we have 
\begin{align*}
 \left\|\sum_{(I,J)\in\cW_j}P_I h_{I,J}\right\|_2
 &\lesssim\left(\sum_{(I,J)\in\cW_j}\|h_{I,J}\|_2^2\right)^{1/2},\\
 \left\|\sum_{(I,J)\in\cW_j}P_I h_{I,J}\right\|_\infty
 &\lesssim\sum_{(I,J)\in\cW_j}\|h_{I,J}\|_\infty.
\end{align*}
Interpolating and taking $h_{I,J}=f_I\overline{f_J}$,
we obtain
\begin{align*}
 \|D_j\|_3
 &\lesssim\left(\sum_{(I,J)\in\cW_j}
 \|f_I\overline{f_J}\|_3^{3/2}\right)^{2/3}\\
 &\lesssim(\log N)^{1/3}
 \left(\sum_{(I,J)\in\cW_j}(m_I m_J)^{3/4}\right)^{2/3},
\end{align*}
where the last inequality follows from \eqref{intervalpair}.

By \eqref{intervalsupport}, $\widehat D_j$ is supported in
$|u|\asymp2^{-j}$. By \eqref{intervalsupport}, for every fixed $t$, the Fourier
transform of $D_j(\cdot,t)$ is supported in $|u|\approx 2^{-j}$.
Applying the Littlewood--Paley inequality to $D_j(\cdot,t)$,
integrating in $t$, and using Minkowski's inequality, we obtain
\begin{align*}
 \left\|\sum_jD_j\right\|_3^2
 &\lesssim\left\|\sum_j|D_j|^2\right\|_{3/2}
 \le\sum_j\|D_j\|_3^2\\
 &\lesssim(\log N)^{2/3}
 \sum_j\left(\sum_{(I,J)\in\cW_j}
 (m_I m_J)^{3/4}\right)^{4/3}.
\end{align*}
It remains to show that
\begin{equation}\label{intervalmass}
 \sum_j\left(\sum_{(I,J)\in\cW_j}
 (m_I m_J)^{3/4}\right)^{4/3}\lesssim1.
\end{equation}

We recall the proof of \cite[(3.19)]{Du}.
Let $\mu=\sum_\theta m_\theta\delta_{c_\theta}$ and put
\[
 M_r(x)=\mu([x-r,x+r]),\qquad
 \mathcal P(r)=\int M_r(x)^{2/3}\,d\mu(x).
\]
Since $\mu$ is a probability measure, $\mathcal P$ is
increasing and $0\le\mathcal P(r)\le1$.

Fix $j$ and put $s=2^{-j}$. Since the intervals $9I$
have bounded overlap and each $I$ has at most  $O(1)$ partners $J$,
$\sum_{(I,J)\in\cW_j}\mu(9I)\lesssim1$.
Thus H\"older's inequality gives
\[
 \left(\sum_{(I,J)\in\cW_j}(m_I m_J)^{3/4}\right)^{4/3}
 \le
 \left(\sum_{(I,J)\in\cW_j}
 \frac{m_I m_J}{\mu(9I)^{1/3}}\right)
 \left(\sum_{(I,J)\in\cW_j}\mu(9I)\right)^{1/3}
 \lesssim
 \sum_{(I,J)\in\cW_j}
 \frac{m_I m_J}{\mu(9I)^{1/3}},
\]
where terms with $\mu(9I)=0$ are omitted.

For every $x\in I$ and $(I,J)\in\cW_j$, we have
\[
 M_{4s}(x)\le\mu(9I),\qquad
 J\subseteq[x-4s,x+4s]\setminus[x-s,x+s].
\]
Since the partners $J$ of each $I$ are disjoint,
\begin{align*}
 \sum_{(I,J)\in\cW_j}\frac{m_I m_J}{\mu(9I)^{1/3}}
 &\le\int\frac{M_{4s}(x)-M_s(x)}
 {M_{4s}(x)^{1/3}}\,d\mu(x)\\
 &\lesssim\mathcal P(4s)-\mathcal P(s),
\end{align*}
where we used
\[
 \frac{a-b}{a^{1/3}}\le\frac32(a^{2/3}-b^{2/3}),
 \qquad 0\le b\le a,\quad a>0.
\]
Summing over $j$ and telescoping proves \eqref{intervalmass}.

Consequently,
\[
 \|f\|_6^2
 \le\|D_{\mathrm{near}}\|_3+\left\|\sum_jD_j\right\|_3
 \lesssim(\log N)^{1/3}.
\]
Taking square roots proves Theorem~\ref{endpoint}.

\section{Improved large-value estimates}\label{largeang}

We now turn to the proof of Proposition~\ref{mixedprop}. Let $(g_\theta)_{\theta\in\Theta}$ be Schwartz functions satisfying
\eqref{supports}, with $\delta$-separated centers in $[0,4)$, and
write $G=\sum_\theta g_\theta$. Suppose
\[
 A_\infty(G)\le b,\qquad b^4A_2(G)^2\le E,
 \qquad b,E>0.
\]
Choose nonnegative numbers $m_\theta$ satisfying
\begin{equation}\label{weightsgain}
 \sum_\theta m_\theta\le1,\qquad
 \|g_\theta\|_\infty^2\le2b^2m_\theta,\qquad
 \|g_\theta\|_2^2\le2b^{-4}Em_\theta.
\end{equation}
Such a choice is possible by our assumptions on
$A_\infty(G)$ and $A_2(G)$.

For a subfamily $\mathcal I\subseteq\Theta$, write
\[
 G_{\mathcal I}=\sum_{\theta\in\mathcal I}g_\theta,
 \qquad m_{\mathcal I}=\sum_{\theta\in\mathcal I}m_\theta.
\]
For an interval $I$, the notation $G_I$ and $m_I$ denotes the
same sums restricted to $c_\theta\in I$. Since
\[
 A_\infty(G_{\mathcal I})^2\le2b^2m_{\mathcal I},\qquad
 A_2(G_{\mathcal I})^2\le2b^{-4}Em_{\mathcal I},
\]
the estimates \eqref{duweak} and \eqref{oneheight} give
\begin{equation}\label{sharpweak}
 \|G_{\mathcal I}\|_{6,\infty}^6\lesssim Em_{\mathcal I}^3,
 \qquad
 \|G_{\mathcal I}\|_6^6\lesssim(\log N)Em_{\mathcal I}^3.
\end{equation}
Here $\|h\|_{p,\infty}^p=\sup_{u>0}u^p|\{|h|>u\}|$. Recall for each integer $j\ge0$, let $\mathcal I_j$ be the collection
of left closed right open dyadic intervals of length $2^{-j}$ in $[0,4)$.

\subsection*{A square-function estimate}

Let $\mathcal J$ be a collection of (necessarily disjoint) dyadic intervals
of length $s\ge\delta$, and put
\[
 S_s=\sum_{J\in\mathcal J}|G_J|^2,
 \qquad m=\max_{J\in\mathcal J}m_J.
\]
Choose a fixed smooth function $\varphi$ supported in $[-2,2]$
and equal to one on $[-1,1]$, and define
\[
 \widehat{Ph}(u,v)=\varphi(u/\delta)\widehat h(u,v).
\]
We claim that
\begin{equation}\label{weakangular}
 \|PS_s\|_\infty\lesssim b^2,\qquad
 \|S_s-PS_s\|_{3,\infty}^3
 \lesssim E\left(\sum_{J\in\mathcal J}m_J^{3/2}\right)^2
 \le Em.
\end{equation}

\begin{proof}[Proof of \eqref{weakangular}]
By \eqref{supports} and the definition of $P$,
$P(g_\theta\overline{g_{\theta'}})=0$ whenever
$|c_\theta-c_{\theta'}|>(2L+2)\delta$. Thus
\[
 \|PS_s\|_\infty
 \lesssim
 \sum_{|c_\theta-c_{\theta'}|\le(2L+2)\delta}
 \|g_\theta\|_\infty\|g_{\theta'}\|_\infty
 \lesssim\sum_\theta\|g_\theta\|_\infty^2
 \lesssim b^2,
\]
where we used the $L^\infty$ boundedness of $P$,
the fact that $c_\theta$'s are $\delta$-separated, and \eqref{weightsgain}.

For the second estimate, set $V_J=(1-P)|G_J|^2$. By \eqref{sharpweak} and Young's inequality for Lorentz
spaces (see the interpolation inequality \cite[Theorem~1.4.19]{Grafakos}),
\[
 \|V_J\|_{3,\infty}
 \lesssim\|G_J\|_{6,\infty}^2
 \lesssim E^{1/3}m_J.
\]

Let $x_J$ be the midpoint of $J$. The support condition
\eqref{supports} gives
\[
 \supp\widehat V_J\subseteq
 \{(u,v):|u|\ge\delta,\quad |v-2x_Ju|\lesssim s|u|\}.
\]
Indeed, $u=\xi-\xi'$ and
$v=(\xi+\xi')u+O(\delta^2)$, while
$|\xi-x_J|+|\xi'-x_J|\lesssim s$.
Choose a fixed smooth compactly supported function $\chi$,
equal to one on a sufficiently large interval, and define
\[
 \widehat{\Pi_Jh}(u,v)
 =\chi\!\left(\frac{v-2x_Ju}{su}\right)\widehat h(u,v),
 \qquad u\ne0.
\]
Then $V_J=\Pi_JV_J$. The symbols have bounded overlap because
the midpoints $x_J$ are $s$-separated. Moreover, the $\Pi_J$
and their adjoints have uniformly bounded weak $(1,1)$ norms:
they are linear conjugates of the fixed smooth homogeneous
multiplier $\chi(v/u)$, to which the H\"ormander--Mikhlin multiplier
theorem \cite[Theorem~6.2.7]{Grafakos} applies.

Take $|g|\le\1_\Omega$, where $|\Omega|<\infty$, and put
$h_J=\Pi_J^*g$. The weak $(1,1)$ bound and the $L^2$ bound
for the level sets of $h_J$ give
\begin{align*}
 |\langle V_J,h_J\rangle|
 &\lesssim E^{1/3}m_J\int_0^\infty
 \min\left\{\frac{|\Omega|}{u},
             \frac{\|h_J\|_2^2}{u^2}\right\}^{2/3}\,du\\
 &\lesssim E^{1/3}m_J|\Omega|^{1/3}\|h_J\|_2^{2/3}.
\end{align*}
$O(1)$ overlap and Plancherel give
$\sum_J\|h_J\|_2^2\lesssim\|g\|_2^2\le|\Omega|$.
Hence H\"older's inequality yields
\begin{align*}
 \left|\left\langle\sum_JV_J,g\right\rangle\right|
 &\lesssim E^{1/3}|\Omega|^{1/3}
 \left(\sum_Jm_J^{3/2}\right)^{2/3}
 \left(\sum_J\|h_J\|_2^2\right)^{1/3}\\
 &\lesssim E^{1/3}|\Omega|^{2/3}
 \left(\sum_Jm_J^{3/2}\right)^{2/3}.
\end{align*}
Testing on level sets of $\sum_JV_J$ proves the weak $L^3$
bound. Finally,
$\sum_Jm_J^{3/2}\le m^{1/2}\sum_Jm_J\le m^{1/2}$.
\end{proof}

\subsection*{Counting separated pairs and triples}

We need a weighted estimate for the number of approximate
solutions to
\[
 \sum_{k=1}^r x_k=\sum_{k=1}^r y_k,\qquad
 \sum_{k=1}^r x_k^2=\sum_{k=1}^r y_k^2,
 \qquad r=2,3.
\]

\begin{lemma}\label{porousbroad}
There is an absolute constant $0<\lambda<10^{-3}$ with
the following property. Fix $C\ge1$. Let $0<t\le1/2$
and $1<R\le t^{-1}$, and put
\[
 p=\min\left\{\frac45,\frac{\log R}{\log(1/t)}\right\},
 \qquad D=\min\{R,(tR)^{-1}\}^{\lambda}.
\]
Suppose the points $x_i\in[0,4)$ are $t$-separated and satisfy
\begin{equation}\label{porouscount}
 \#\{i:x_i\in J\}\le CRD|J|^p
 \qquad(t\le|J|\le4)
\end{equation}
for every interval $J$. Choose a dyadic $a$ such that
\[
 D^{-4/p}\le a\le\min\{2D^{-4/p},1\}.
\]
For $r=2,3$, let $\mathcal A_r$ be the set of ordered tuples
$I=(i_1,\ldots,i_r)$ satisfying
$|x_{i_k}-x_{i_l}|\ge a$ whenever $k\ne l$.
For nonnegative weights $b_i$, write
\[
 v(x)=(x,x^2),\qquad
 V_I=\sum_{k=1}^r v(x_{i_k}),\qquad
 b_I=\prod_{k=1}^r b_{i_k}.
\]
Then, for each fixed $C_2\ge1$,
\begin{equation}\label{porousbroadineq}
 \sum_{\substack{I,I'\in\mathcal A_r\\|V_I-V_{I'}|\le C_2t}}
 b_Ib_{I'}
 \lesssim_{C,C_2}M_r\left(\sum_i b_i^2\right)^r,
 \qquad M_2=D^5,\quad M_3=RD^{-3}.
\end{equation}
\end{lemma}

The proof is given in Appendix~\ref{counting}. The two estimates
will be used together: the triple estimate gives a factor
$D^{-3}$, while the pair estimate makes the sum over large
values of the square function converge.

\subsection*{The large-value estimate}

\begin{lemma}\label{sparselevel}
Let $G$ and its masses satisfy \eqref{weightsgain}.
Let $t,R,p,D$ be as in Lemma~\ref{porousbroad}, with
$t\ge\delta$. Suppose the centers of $G$ lie in $n\ge1$ distinct
dyadic intervals $I_i$ of length $t$, with $m_{I_i}\le C/R$,
and that their midpoints satisfy \eqref{porouscount}.
If $T^2\ge C_*nb^2$, where $C_*$ is sufficiently large
depending on $C,L,A_0$, then
\begin{equation}\label{sparseconclusion}
 T^6|\{|G|\ge T\}|\lesssim_C E/D,\qquad
 \int_{\{|G|\ge T\}}|G|^6\lesssim_C(\log N)E/D.
\end{equation}
\end{lemma}

\begin{proof}
Implicit constants in this proof may depend on $C,L,A_0$.
We first prove the weak estimate. Let $a$ be the scale from
Lemma~\ref{porousbroad}. Since
$p\ge\frac45\log R/\log(1/t)$ and $D\le R^\lambda$, we have
\[
 a\ge D^{-4/p}\ge t^{5\lambda}\ge t.
\]
Thus each $I_i$ is contained in a dyadic interval of length $a$.

\medskip
\noindent\emph{Step 1: Reduce to products from separated intervals.}
Group the $I_i$ into intervals $J$ of length $a$. By
\eqref{porouscount},
\[
 m_J\le\frac CR\#\{i:I_i\subset J\}
 \lesssim Da^p\lesssim D^{-3}.
\]
For $S_a=\sum_{|J|=a}|G_J|^2$, \eqref{weakangular} therefore
gives
\[
 T^6|\{S_a>cT^2\}|\lesssim_c ED^{-3},
\]
where $c>0$ is a sufficiently small fixed constant.
The bounded part $PS_a$ is absorbed here because
$T^2\ge C_*nb^2\ge C_*b^2$.

For $r=2,3$, let $F_r$ be the sum of the terms in the expansion
of $G^r$ whose $r$ intervals $J$ are distinct and pairwise
nonadjacent. Then
\[
 |G^2-F_2|\le3S_a,\qquad
 |G^3-F_3|\lesssim |G|S_a+S_a^{3/2}.
\]
For the second inequality, apply inclusion--exclusion to the
three possible equal or adjacent pairs. A single pair leaves
the third factor free. Two such constraints put all three
intervals within two cells of one another, and contribute at
most $O(\sum_J|G_J|^3)\le O(S_a^{3/2})$.
Consequently, on
\[
 \Omega=\{|G|\ge T,\ S_a\le cT^2\},
\]
we have $|F_2|\gtrsim T^2$ and $|F_3|\gtrsim T^3$.

\medskip
\noindent\emph{Step 2: Estimate the local second moments.}
Tile $\R^2$ by squares $Q$ of side $t^{-1}$, and put
\[
 S_t=\sum_i|G_{I_i}|^2,\qquad
 Y=t^2(1+t|\cdot|)^{-8}*S_t,\qquad u_Q=\inf_QY.
\]
The smoothing allows us to control $S_t$ by the single number
$u_Q$, with a polynomial loss away from $Q$.
Indeed, the Fourier support of $S_t$ lies in a ball of radius
$O(t)$, so Fourier reproduction and comparison of the kernel give
\[
 S_t(X)\lesssim Y(X)
 \lesssim u_Q\bigl(1+t\,\dist(X,Q)\bigr)^8.
\]
We claim that
\[
 |Q|^{-1}\int_Q|F_r|^2\lesssim M_ru_Q^r,
 \qquad r=2,3.
\]
To prove this, let $X_Q$ be the center of $Q$ and choose a
nonnegative Schwartz cutoff
$\phi_Q(X)=\phi(t(X-X_Q))\ge\1_Q(X)$ whose Fourier transform
is supported in a ball of radius $O(t)$.
Expand $F_r$ into products of the $G_{I_i}$. If $x_i$ is the
midpoint of $I_i$, then $\widehat{G_{I_i}}$ is supported within
$O(t)$ of $v(x_i)$. Thus a pair of tuples $I,I'$ contributes
to $\int\phi_Q|F_r|^2$ only if
$|V_I-V_{I'}|\le C_2t$, for a fixed $C_2$.
The nonadjacency condition defining $F_r$ also ensures that
the entries of each tuple are separated by at least $a$.
Taking absolute values and applying \eqref{porousbroadineq}
pointwise with $b_i=|G_{I_i}(X)|$, we obtain
\[
 \int\phi_Q|F_r|^2
 \lesssim M_r\int\phi_Q S_t^r
 \lesssim M_r|Q|u_Q^r.
\]
The last inequality uses the rapid decay of $\phi_Q$.
This proves the claim.

\medskip
\noindent\emph{Step 3: Sum over the squares.}
By Cauchy--Schwarz, $|G|^2\le nS_t$, so every square meeting
$\Omega$ satisfies $u_Q\gtrsim T^2/n$.
At scale $t$, \eqref{weakangular} gives
$\|PS_t\|_\infty\lesssim b^2$ and
$\|(1-P)S_t\|_{3,\infty}^3\lesssim E/R$.
Convolving these bounds with the kernel defining $Y$ yields
\[
 |\{Y\ge u\}|\lesssim\frac{E}{Ru^3}
 \qquad(u\ge C_0b^2).
\]
Since $T^2/n\ge C_*b^2$, this applies at every relevant height.
In particular,
\[
 \sum_{\substack{Q\\u\le u_Q<2u}}|Q|
 \lesssim\frac{E}{Ru^3},
 \qquad u\gtrsim T^2/n.
\]
On each square, Chebyshev's inequality and Step 2 give
\[
 T^6|\Omega\cap Q|
 \lesssim |Q|\min\{D^5T^2u_Q^2,\ RD^{-3}u_Q^3\}.
\]
Grouping the squares by dyadic values of $u_Q$, we conclude
that
\begin{align*}
 T^6|\Omega|
 &\lesssim E\sum_{\substack{u\ {\rm dyadic}\\u\gtrsim T^2/n}}
 \min\left\{D^{-3},\frac{D^5T^2}{Ru}\right\}\\
 &\lesssim ED^{-5/3}
 \sum_{\substack{u\ {\rm dyadic}\\u\gtrsim T^2/n}}
 \left(\frac{T^2}{Ru}\right)^{1/6}\\
 &\lesssim ED^{-5/3}(n/R)^{1/6}
 \lesssim ED^{-3/2}\lesssim E/D.
\end{align*}
Here we used $\min(x,y)\le x^{5/6}y^{1/6}$ and
$n\lesssim RD$, the latter following from \eqref{porouscount}
with $J=[0,4)$. Together with the bound for
$\{S_a>cT^2\}$, this proves the first estimate in
\eqref{sparseconclusion}.

The same bound holds at every height $\alpha\ge T$.
Since $|G|\lesssim b\sqrt N$, integration over the level sets
gives
\[
 \int_{\{|G|\ge T\}}|G|^6
 =T^6|\{|G|\ge T\}|+
 6\int_T^\infty\alpha^5|\{|G|>\alpha\}|\,d\alpha
 \lesssim(\log N)E/D.
\]
\end{proof}

\section{Successive projections between separated intervals}\label{projection}

Consider two sums $U,V$ as in \eqref{weightsgain} on intervals
at distance at least one. Denote the amplitudes, in either order,
by $a\le b$, and put $d=\log_2(b/a)$ and $H=\log_2 N$.
All estimates below allow arbitrary translations of either sum.
The passage from intervals of length $2^{-j}$ to intervals of length $2^{-2j}$ at each projection follows
the efficient congruencing argument of Li \cite[Lemmas 1.4 and 1.5]{Li}.
Here we restrict the integral to a level set and stop separately
on intervals of small relative mass.

\begin{lemma}\label{restrictedtiny}
For $T=b2^{d/4}$ we have
\begin{equation}\label{rtbilin}
 \int_{\{\min(|U|,|V|)\le T\}} |UV|^3\lesssim E2^{-3d/4}.
\end{equation}
Suppose moreover that the centers of $V$ lie in an interval of
length $2^{-j}$, where $1\le j\le H$ is an integer.
Then, with $\omega=j/H$,
\begin{equation}\label{rtmixed}
 \int |UV|^3\lesssim E\omega^{-1}2^{-d\omega/8}.
\end{equation}
If $K\ge2$ is an integer, $4Kj\le H$, $0\le KX\le d$, and
every interval in $\mathcal I_{Kj}$ on the $U$ side has mass
at most $2^{-KX}$, then
\begin{equation}\label{condtail}
 \int |UV|^3\lesssim (\log N)E2^{-X/24}.
\end{equation}
\end{lemma}

\begin{proof}
By \eqref{sharpweak}, both weak $L^6$ norms are $O(E^{1/6})$.
Also $\int|UV|^2\lesssim Ea^2 b^{-4}$ by Plancherel.
Indeed the sum of a pair of frequencies determines the two
centers to within $O(\delta)$, since the map
$(x,y)\mapsto(x+y,x^2+y^2)$ has Lipschitz inverse on the two
separated intervals. Thus the pair sums have bounded overlap.
Use the supremum bounds on the side of amplitude $a$ and the
$L^2$ bounds on the other. Where both moduli are at most
$b2^{d/2}$ this gives a cubic integral $O(E2^{-d})$.
If, say, $|U|>b2^{d/2}$ and $|V|\le T$, integrate the weak
bound for $U$ to obtain $O(T^3 E(b2^{d/2})^{-3})$.
This proves \eqref{rtbilin}.

\emph{One projection.} Put
\[
 M_\gamma(U,V)=\gamma^2\int_{\{|V|\ge\gamma\}}|UV|^2.
\]
Suppose the centers of $V$ span an interval of length at most
$r$, with $r\ge\delta$. Partition $U$ into sums $A_i$ on
dyadic intervals of a common length
$s\ge\max(r^2,\delta)$. We claim that for some fixed $c>0$,
\begin{equation}\label{rtprojection}
 M_\gamma(U,V)\lesssim
 \gamma^2\sup_{V'}\int_{\{|V'|\ge c\gamma\}} |V'|^2\sum_i |A_i|^2,
\end{equation}
where $V'$ ranges over translates of $V$.

Let $z$ be the midpoint of the span of the centers of $V$
and put $e=(-2z,1)$.
The line frequencies $\eta-2z\xi$ of $V$ differ from $-z^2$
by $O(r^2)$. Choose a band-limited kernel
$\phi(t)\asymp(1+t^2)^{-1}$, for instance the sum of
$(\sin t/t)^2$ and its translate by $\pi/2$.
Write $\phi_r(t)=r^2\phi(r^2t)$ and use $*_e$ for convolution
along $e$. Reproduction by a modulated Schwartz kernel and
Cauchy--Schwarz give $|V|^2\lesssim\phi_r*_e |V|^2$.
On $|V|\ge\gamma$ we may therefore majorize $|V|^2$ by a
fixed multiple of
\[
 W=\phi_r*_e\big(|V|^2\1_{\{|V|\ge c\gamma\}}\big)
\]
by absorbing the contribution below $c\gamma$.
The line frequencies of $W$ are $O(r^2)$. For a cross term
in $\int W|U|^2$ to contribute, the values of $x^2-2zx$ at
the two centers must thus differ by $O(r^2+\delta)$.
The derivative has modulus at least two on the interval of $U$,
so each $A_i$ has boundedly many partners. Hence
$\int W|U|^2\lesssim\int W\sum_i |A_i|^2$.
Expanding the convolution gives \eqref{rtprojection}.

\emph{Iteration.}
For $n\ge0$ set $h=2^{n+1}j$, $L_n=2^{n+1}-1$.
Fix $u\ge0$. Let the tested family be $U$ for even $n$ and $V$
for odd $n$. Suppose either $h\ge H$ or every cell in $\mathcal I_h$
of the tested family has mass at most $2^{-3L_nu}$.
We prove by induction on $n$ that
\begin{equation}\label{projtarget}
 M_\gamma(U,V)\le CE2^{-u}\qquad
 (\gamma\ge b2^{L_nu/2}).
\end{equation}

Apply \eqref{rtprojection} with $s=2^{-\min(2j,\lfloor H\rfloor)}$
and write $p_i$ for the mass of $A_i$. If $2j\ge H$ stop on all
children. Otherwise stop on those with $p_i\le2^{-3u}$.
This stops every child when $n=0$.
For the stopped children write $S=\sum_{\rm stopped}|A_i|^2$.
By \eqref{weakangular} we have $S=S_0+S_1$ with
$\|S_0\|_\infty\lesssim b^2$ and
$\|S_1\|_{3,\infty}\lesssim E^{1/3}2^{-u}$.
If $2j\ge H$, simply use $S\lesssim b^2$ since each cell contains
at most two centers. The stopped contribution to \eqref{rtprojection}
is $O(E((b/\gamma)^2+2^{-u}))=O(E2^{-u})$.
Indeed $\int_{|V'|\ge c\gamma}|V'|^2\lesssim E\gamma^{-4}$,
and weak H\"older gives
\[
 \gamma^2\int_{|V'|\ge c\gamma}|V'|^2|S_1|
 \lesssim \gamma^2\|V'\|_{6,\infty}^2
 \|S_1\|_{3,\infty}|\{|V'|\ge c\gamma\}|^{1/3}.
\]

For a continuing child let $U_i=A_i/\sqrt{p_i}$, dividing its
masses by $p_i$ so \eqref{weightsgain} still holds. Apply the
induction hypothesis to $(V',U_i)$ with $(n-1,2j,2u)$ in place
of $(n,j,u)$. Indeed $h$ and the side tested using $\mathcal I_h$ stay
the same, its masses increase by at most $2^{3u}$, and
$L_n-1=2L_{n-1}$. Thus $\beta=C^{1/4}\gamma2^{-u/2}$ meets
the next threshold for $C\ge1$. Splitting at $|U_i|=\beta$ gives
\[
 \gamma^2\int_{|V'|\ge c\gamma}|V'U_i|^2
 \lesssim E(\beta/\gamma)^2+
         (\gamma/\beta)^2 M_\beta(V',U_i)
 \lesssim \sqrt C E2^{-u}.
\]
Multiply by $p_i$ and sum using $\sum_i p_i\le1$.
Choosing $C$ large proves \eqref{projtarget}.

\emph{Summation.} For $\gamma\ge T$, Cauchy--Schwarz and
$\gamma^2\int_{|V|\ge\gamma}|U|^4\lesssim E$ give
\[
 \int_{\gamma\le|V|<2\gamma}|UV|^3
 \lesssim E^{1/2} M_\gamma(U,V)^{1/2}.
\]
For \eqref{rtmixed} take $n$ least with $2^{n+1}j\ge H$.
Since $L_n\le 2/\omega$, choose $u=\omega\log_2(\gamma/b)$ and sum
the geometric series over $\gamma=2^kT$, $k\ge0$.
For \eqref{condtail} take $n$ least even with $2^{n+1}\ge K$.
Then $Kj\le h\le4Kj\le H$ and $L_n\le4K$, so $u=X/12$ is
admissible throughout since $KX\le d$. Only $O(\log N)$ ranges occur
since $\|V\|_\infty\lesssim b\sqrt N$. Adding \eqref{rtbilin}
finishes both estimates.
\end{proof}

\section{Local estimates for two separated intervals}
\label{local-unrestricted}

For a family $G$ of amplitude $b$ and a set $U$ of its indices put
\begin{equation}\label{rhokernel}
 \kappa(X)=N^{-2}(1+|X|/N)^{-4},\qquad
 \rho_U=b^{-2}\kappa*\sum_{\theta\in U}|g_\theta|^2 .
\end{equation}
By smooth reproduction in frequency balls of radius $O(N^{-1})$
and Cauchy--Schwarz, $\sum_{\theta\in U}|g_\theta|^2\lesssim b^2\rho_U$.

\begin{lemma}\label{lowdensity}
Let $G_1,G_2$ satisfy \eqref{weightsgain} with the same $b,E$
on two intervals of length at most $4r$ in $[0,4)$ at distance at
least $r$, where $C/N\le r\le1$ and $C$ is sufficiently large.
Write $Z=\min(|G_1|,|G_2|)$ and let $\rho$ be the density of the
union of the two families. For $1\le M\le N$ and any square $Q$
of side $R=N^2/M$ we have
\begin{equation}\label{unres-local}
 \frac1{|Q|}\int_Q |G_1G_2|^2 Z^2\lesssim \frac{\log N+M}{r} b^6,\qquad
 \frac1{|Q|}\int_Q |G_1G_2|^2\lesssim \frac{b^4}{r}.
\end{equation}
For $0<\gamma\le1$ and $T\ge C b\sqrt\gamma$ we also have
\begin{equation}\label{lowpair}
 T^6|\{Z\ge T,\ \rho\le\gamma\}|\lesssim r^{-1}\gamma E.
\end{equation}
\end{lemma}

\begin{proof}
We use the following consequence of transversality. Suppose
$\widehat H_i$ is supported where $|\eta-\xi^2|\lesssim s$ and
$\xi$ lies within $r/4$ of the $i$th interval. Then
\begin{equation}\label{localtrans}
 \|H_1H_2\|_2^2\lesssim r^{-1}s^2\|H_1\|_2^2\|H_2\|_2^2.
\end{equation}
Indeed at output $(u,v)$, the intersection of the first support
with the reflection of the second about $(u,v)/2$ has area
$O(s^2/r)$. The condition
$|\xi^2+(u-\xi)^2-v|\lesssim s$ restricts $\xi$ to length $O(s/r)$,
since the derivative has constant sign and modulus at least $r$.
Then $\eta$ ranges over length $O(s)$. Apply Cauchy--Schwarz
in the convolution and Plancherel.

\emph{Common normalization.}
Fix a Schwartz function $\phi$ with Fourier support in the unit ball
and $|\phi|\ge1$ on the centered unit square. Use the following data
for the two estimates, with $X_Q$ the center of $Q$.
\[
\renewcommand{\arraystretch}{1.25}
\begin{array}{c|c|c|c|c}
 &f_\theta & E' & \Omega & \gamma\\ \hline
 \eqref{unres-local}& b^{-1} g_\theta \phi((X-X_Q)/R)
                      & R^2 & Q &1\\
 \eqref{lowpair}& b^{-1} g_\theta & b^{-6}E & \{\rho\le\gamma\}
                    &\text{as given}
\end{array}
\]
Take $M=1$ in the second row. In both cases we have
\[
 \|f_\theta\|_\infty^2\lesssim m_\theta,\quad
 \|f_\theta\|_2^2\lesssim E'm_\theta,\quad
 |\xi-c_\theta|\lesssim N^{-1},\quad |\eta-\xi^2|\lesssim R^{-1}
 \quad\text{on }\supp\widehat f_\theta .
\]
Let $F_i$ be the corresponding sums. Then
$\|F_i\|_2^2\lesssim E'$ by bounded overlap. Applying
\eqref{localtrans} with $s=R^{-1}$ in the first row proves the
product bound in \eqref{unres-local}. Also, for either row,
\begin{equation}\label{localpt}
 \sum_\theta |f_\theta(Y)|^2
 \lesssim\gamma(1+|X-Y|/N)^4\qquad(X\in\Omega).
\end{equation}
For the second row compare $\kappa$ in \eqref{rhokernel} at the two points.

\emph{Partition at a given height.}
Let $A_\alpha=\{X\in\Omega:\min(|F_1|,|F_2|)\ge\alpha\}$.
For $\alpha\ge\sqrt{C_0\gamma}$ take
$\beta=C_0\gamma/\alpha^2$, with $C_0$ a large fixed constant.
Omit the centers of mass greater than $\beta$. Cut each side at
these centers and divide each remaining string, in order, into
consecutive blocks $J$, ending a block as soon as its mass
reaches $\beta$. Thus $m_J\le2\beta$ and both the number of
blocks and the number of omitted centers are $O(\beta^{-1})$.
Write
\[
 W_\alpha=\sum_J |F_J|^2,\qquad F_J=\sum_{\theta\in J}f_\theta .
\]
Let $P$ be a smooth cutoff in the first Fourier variable equal to
one on $|u|\le1/N$ and supported in $|u|\le2/N$. We claim
\begin{equation}\label{localclaim}
 \int_{A_\alpha}|F_1F_2|^2\lesssim r^{-1}\|(1-P)W_\alpha\|_2^2.
\end{equation}

For $s=2^j/N$, $j\ge0$, $s\le c r$ with $c>0$ small, put
$\kappa_s(X)=s^2(1+s|X|)^{-8}$ and $D_s=\kappa_s*W_\alpha$.
In order of increasing $s$ select the first squares $Q'$ of side
$s^{-1}$ in nested grids for which $\inf_{Q'} D_s>C_1\gamma$.
These squares are disjoint. Keep those meeting $\Omega$.
For $X\in\Omega$, the bound
$|PW_\alpha(Y)|\lesssim\gamma(1+|X-Y|/N)^4$
follows from \eqref{localpt}. Indeed only boundedly many partners
per center survive $P$, and its kernel in the first variable
decays rapidly on scale $N$. Thus on a kept square
$|\kappa_s*PW_\alpha|\lesssim\gamma$ since $s\ge N^{-1}$.
Choosing $C_1$ large and applying the $L^2$ Hardy--Littlewood
maximal inequality gives
\[
 \sum_{Q'\ {\rm kept}}\int_{Q'}D_s^2
 \lesssim \int\sup_s |\kappa_s*(1-P)W_\alpha|^2
 \lesssim\|(1-P)W_\alpha\|_2^2 .
\]

On $Q'\cap\Omega$ the blocks of diameter at most $s$ satisfy
$\sum_{\operatorname{diam}J\le s}|F_J|^2\lesssim\gamma$.
At $s=N^{-1}$ this is \eqref{localpt} by separation.
Otherwise the failed parent test gives $D_{s/2}\lesssim\gamma$
throughout $Q'$ by comparability of the kernel on that scale.
Each such block has Fourier support in a ball of radius $O(s)$,
so smooth reproduction gives
$|F_J|^2\lesssim\kappa_{s/2}*|F_J|^2$.
At points of $\Omega$ outside the selected squares the same
argument at the last scale $s\asymp r$ covers all blocks, since
each side has length at most $4r$.
By Cauchy--Schwarz and \eqref{localpt}, the omitted centers
and the small blocks together contribute at most
$C'(\gamma/\beta)^{1/2}\le\alpha/2$ if $C_0$ is sufficiently large.
Hence $A_\alpha$ is covered by the kept squares, and there
the sums $H_i$ of the blocks of diameter greater than $s$ on
each side satisfy $|F_i|\le2|H_i|$ on $A_\alpha\cap Q'$.

For $\phi_{Q'}(X)=\phi(s(X-X_{Q'}))$ and $Y\in Q'$ we have
\[
 \|\phi_{Q'}H_i\|_2^2\lesssim
 \sum_J\|\phi_{Q'}F_J\|_2^2\lesssim s^{-2}D_s(Y).
\]
The first bound uses bounded overlap in the first frequency,
since the retained blocks span disjoint intervals longer than $s$,
enlarged by $O(s)$. The second uses decay of $\phi$.
The Fourier supports of $\phi_{Q'}H_i$ are within $O(s)$ of the parabola and
their first coordinates within $r/4$ of the respective intervals
since $N^{-1}\le s\le cr$. Apply \eqref{localtrans} to
$\phi_{Q'}H_i$ and average over $Y$ to get
$\int_{A_\alpha\cap Q'}|F_1F_2|^2\lesssim r^{-1}\int_{Q'}D_s^2$.
Summing proves \eqref{localclaim}.

\emph{Counting pairs in a block.}
Order the centers by rank $k$. A product $f_k\overline{f_l}$
can contribute at $(u,v)$ with $|u|\ge1/N$ only if
\[
 |c_k-c_l-u|\lesssim N^{-1},\qquad
 \left|c_k-\tfrac12(v/u+u)\right|\lesssim N^{-1}+(R|u|)^{-1}
\]
since $v=(2\xi-u)u+O(R^{-1})$. The multiplicity at such a
frequency is $O(1+M/(N|u|))$, hence $O(1+M/(1+|k-l|))$
for every contributing pair since $|k-l|\le N|u|+O(1)$. By Plancherel and
$\|f_k\overline{f_l}\|_2^2\lesssim E'm_km_l$,
\[
 \|(1-P)W_\alpha\|_2^2\lesssim E'
 \sum_{J}\sum_{k,l\in J}
 \left(1+\frac{M}{1+|k-l|}\right)m_k m_l .
\]
For $M=1$ this is $O(E'\beta)$ since $m_J\le2\beta$.
Applying \eqref{localclaim} at $\alpha=T/b$ proves \eqref{lowpair}.

For the first row sum \eqref{localclaim} with weight $\alpha^2$
over dyadic $\alpha\ge\sqrt{C_0}$. If $k\le l$ occur in the same block,
$S_{k,l}=\sum_{i=k}^l m_i\le 2C_0/\alpha^2$, so the weights for this
pair sum to $O(1/S_{k,l})$. For any $n\ge1$, with masses extended
by zero beyond the last center,
\[
 \sum_k m_k\sum_{l=k}^{k+n-1}\frac{m_l}{S_{k,l}}
 \le \sum_k m_k\left(1+\log\frac{S_{k,k+n-1}}{m_k}\right)
 \lesssim 1+\log n .
\]
The first bound follows by integrating $1/u$, the second by Jensen
since $\sum_k S_{k,k+n-1}\le n\sum_k m_k$.
Taking $n$ equal to the number of centers for the first term in
the multiplicity bound, and $n=2^j$ for the second, gives a cost
of $O(E'(\log N+M\sum_{j\ge0}2^{-j}(1+j)))=O(E'(\log N+M))$.
Bounded heights follow from the product estimate. This proves
\eqref{unres-local}.
\end{proof}

\section{Removing concentrated directions}\label{massdepth}

At a given height we want each surviving cell to have small mass.
The next lemma tests the masses of intervals in $\mathcal I_m,\mathcal I_{2m},\ldots$.
The slow increase of $L_k/(km)$ ensures that the first failed test
gives a family to which Lemma~\ref{sparselevel} applies.

\begin{lemma}\label{barrier}
Put $\tau=\lambda/100$ and let $G$ satisfy \eqref{weightsgain}.
Let $X$ be sufficiently large and $m\ge X$ an integer.
Suppose every cell in $\mathcal I_m$ has mass at most $2^{-X}$. Given $q\ge X$, one can remove a
subfamily with sum $W$ such that for every $T\ge b2^{q/2}$
\begin{equation}\label{delete}
 T^6|\{|W|\ge T/4\}|\lesssim E2^{-cX},\qquad
 \int_{\{|W|\ge T/4\}}|W|^6\lesssim (\log N)E2^{-cX}.
\end{equation}
For each remaining center write $x_v=-\log_2 m_{I_v}$, using
the original mass of the interval $I_v\in\mathcal I_v$ containing it. Then for integers
$1\le k\le (\log_2 N)/m$,
\begin{equation}\label{barstop}
 x_{km}\ge\min\{L_k,4q/5\},\qquad
 L_k=\min\{4km/5,\tau^3 k^{1+\tau}X\}.
\end{equation}
\end{lemma}

\begin{proof}
Remove a center at the first failure of \eqref{barstop}, say at
$(k+1)m$. Since $x_m\ge X$, we must have
$\tau^3(k+1)^{1+\tau}>1$, hence $k\ge2/\tau$.
For this class use the preceding partition $\mathcal I_{km}$ and put
$t=2^{-km}$, $R=2^{L_k}$ and $p=L_k/(km)$. Then
\[
 L_k\le x_{km}\le x_{(k+1)m}<L_{k+1}\le(1+\tau)L_k,\qquad
 x_v\ge vp-2\tau L_k\quad(0\le v\le km).
\]
Indeed $x_{(k+1)m}<4q/5$ forces $x_{hm}\ge L_h$ for
$1\le h\le k$ by the earlier tests. For $h=\lfloor v/m\rfloor$
use $x_v\ge L_k(h/k)^{1+\tau}$, also true for $h=0$, and
$z^{1+\tau}\ge z-\tau$ on $[0,1]$.

Each occupied $t$-cell thus has original mass between
$R^{-1-\tau}$ and $R^{-1}$, while each ancestor of length $u$
has mass at most $R^{2\tau}u^p$. Covering test intervals by
boundedly many dyadic cells of comparable size gives the count
$O(R^{1+3\tau}u^p)$ for the midpoints. Since $p\le4/5$,
$D=\min\{R,(tR)^{-1}\}^\lambda\ge R^{\lambda/4}$.
There are at most $R^{1+\tau}$ cells and
$T^2R^{-2\tau}\ge b^2R^{5/4-2\tau}$. Thus for the sum $W_k$
of this class Lemma~\ref{sparselevel} gives
\[
 T^6|\{|W_k|\ge TR^{-\tau}\}|\lesssim E R^{6\tau}/D.
\]
Since $L_k\ge \tau^3 kX$, the thresholds sum to less than $T/4$
and the bounds sum to $O(E2^{-cX})$. Summing over heights up to
$O(b\sqrt N)$ proves the second bound.
\end{proof}

\subsection*{A mass bound on one side}
\begin{lemma}\label{lightpair}
Under the hypotheses of Proposition~\ref{mixedprop}, assign masses
as in \eqref{weightsgain}. Take $X=\lfloor\epsilon d\rfloor$
with $\epsilon>0$ a sufficiently small absolute constant.
Put $m=1000X$. If every cell in $\mathcal I_m$ on the $G$ side has mass
at most $2^{-X}$, then
\begin{equation}\label{frostsep}
 \int |FG|^3\lesssim_\epsilon (\log N)E2^{-cd}
\end{equation}
for some $c=c(\epsilon)>0$.
\end{lemma}

\begin{proof}
By \eqref{sharpweak} we can assume $d$, hence $X$, sufficiently
large. If $\log_2 N<d$, then $\|F\|_\infty\lesssim a\sqrt N
\lesssim b2^{-d/2}$ and \eqref{rtbilin} suffices.
Take $\tau=\lambda/100$, $A=2^{d/10}$, $r=2^{-m}$ and
$Z=\min(|F|,|G|)$.
By \eqref{rtbilin} it suffices to consider $|G|\ge b2^{d/4}$.
On this set we estimate $Z^6$, since Cauchy--Schwarz with
$\max(|F|,|G|)^6$ then gives \eqref{frostsep} by \eqref{sharpweak},
with a possibly smaller $c$.

For integers $\lfloor d/2\rfloor\le q\le\lfloor\log_2 N\rfloor$
put $Q=2^q$, $\alpha=b\sqrt Q$ and
$\Omega_Q=\{\alpha\le|G|<\sqrt2\,\alpha\}$.
Extend the last range to infinity. We still have $|G|\lesssim\alpha$
there by the triangle inequality.

\emph{The mass bound for intervals in $\mathcal I_q$.}
Apply Lemma~\ref{barrier} at $q$ and let $U_Q$ consist of the
surviving centers whose cells in $\mathcal I_q$ have mass at most $A/Q$.
We claim
\begin{equation}\label{frostdiscard}
 \alpha^6|\{|G-G_{U_Q}|\ge\alpha/2\}|\lesssim E2^{-cd}.
\end{equation}
Indeed, for survivors, \eqref{barstop} implies
$x_v\ge4v/5-C_\tau m$ for $0\le v\le q$. To see this, take
$k=\lfloor v/m\rfloor$ and note that $L_k=4km/5$ for all
$k\ge C'_\tau$ since $m=1000X$.
Choose $\epsilon$ so small that $C_\tau m\le\lambda d/100$
and $m\le d/1000$.

Group the surviving centers outside $U_Q$ by
$h=q-\lfloor x_q\rfloor\ge d/10$. With $t=1/Q$ and
$R=2^{q-h}$, the occupied cells have original masses between
$1/(2R)$ and $1/R$. The lower bound on $x_q$ gives $q-h\ge h$,
so $D=2^{\lambda h}$. Each ancestor of length $u\le1$ has mass
at most $Du^{4/5}\le Du^p$. Dividing by $1/(2R)$ and covering
a test interval by boundedly many dyadic cells proves
\eqref{porouscount}. There are at most $2R$ cells.
For their sum $V_h$, Lemma~\ref{sparselevel} thus gives
\[
 \alpha^6|\{|V_h|\ge2^{-\tau h}\alpha\}|
 \lesssim E 2^{(6\tau-\lambda)h},
\]
since $2^{-2\tau h}\alpha^2=b^2R2^{(1-2\tau)h}$.
The thresholds sum to less than $\alpha/4$ for large $d$.
Together with \eqref{delete} this proves \eqref{frostdiscard}.

\emph{Reduction to large local averages.}
Where $|G_{U_Q}|\ge\alpha/2$, either one of its $r$-cell sums has
modulus at least $\alpha/20$, or two nonadjacent ones have moduli
$\gtrsim r\alpha$. In the absence of the first alternative,
remove a largest cell and its two neighbors and use the triangle
inequality on the rest.
The weak estimate \eqref{sharpweak} for the individual cells
and \eqref{lowpair} for the $O(r^{-2})$ nonadjacent pairs give
\[
 \alpha^6|\{|G_{U_Q}|\ge\alpha/2,\ \rho_{U_Q}\le A^{-1}\}|
 \lesssim E\left(\sum_{|I|=r}m_I^3+r^{-9}A^{-1}\right)
 \lesssim 2^{-cd} E.
\]
Indeed the density of each pair is at most $\rho_{U_Q}$,
$r\alpha\gg b A^{-1/2}$ and $m_I\le 2^{-X}$.
Together with \eqref{frostdiscard}, these exceptions cost
$O(2^{-cd} (\log N)E)$ in the integral of $Z^6$ over all $O(\log N)$ ranges.

Put $w_Q=Z^6\1_{\Omega_Q\cap\{\rho_{U_Q}>A^{-1}\}}$ and
$w=\sum_Q w_Q$. For every square $Q'$ of side $N^2/M$,
$1\le M\le N$, we have
\begin{equation}\label{frostmean}
 \frac1{|Q'|}\int_{Q'}w\lesssim (\log N+M)a^2b^4,\qquad
 \frac1{|Q'|}\int_{Q'}w_Q\lesssim Q a^2b^4 .
\end{equation}
Indeed apply \eqref{unres-local} with separation one to
$((b/a)F,G)$, using the common amplitude $b$ and energy bound
$(b/a)^6E$. Use $Z^6\le |FG|^2\min((b/a)|F|,|G|)^2$ for the
first estimate and $w_Q\lesssim Q b^2|FG|^2$ for the second.

\emph{All heights together.}
Omit centers never retained, and set
\[
 T_\theta=\max\{Q:\theta\in U_Q\},\qquad
 h_\theta=\sum_{Q:\theta\in U_Q}w_Q\le w.
\]
For each dyadic $M\le N$ and
each interval $J$ of length $O(1/M)$,
\begin{equation}\label{frosttrunc}
 \sum_{c_\theta\in J,\ T_\theta\ge M} m_\theta\lesssim A/M.
\end{equation}
In each grid cell of length $1/M$, such centers lie in the
maximal dyadic subintervals $I$ with $m_I\le A|I|$,
since their cells of length $1/T_\theta$ have this property.
The maximal intervals are disjoint.

For a centered parallelogram $P$ and $0\le h\le w$ we use
\begin{equation}\label{fourierball}
 \int_P|\widehat h|^2\lesssim \int_{2P}|\widehat w|^2
 \lesssim \|w\|_1\sup_{Q'}\frac1{|Q'|}\int_{Q'}w ,
\end{equation}
where the second bound is asserted only for a square of side $s$,
with $Q'$ ranging over squares of side $1/s$.
Indeed majorize $\1_P$ by a smooth cutoff supported in $2P$
with nonnegative inverse transform, obtained by convolving a
bump on $P$ with its reflection. Expanding the square in physical
space allows us to replace $h$ by $w$. For the second bound repeat
at scale $2s$ and sum the rapidly decreasing kernel over a grid
of squares of side $1/s$.

The Fourier support of $|g_\theta|^2$ lies in
$\Pi_\theta=\{|\xi|\le C/N,\ |\eta-2c_\theta\xi|\le C/N^2\}$.
Since $\rho_{U_Q}>A^{-1}$ on $\{w_Q>0\}$, Plancherel and
Cauchy--Schwarz give
\begin{equation}\label{frostdual}
 A^{-2}\|w\|_1^2\le\left(\sum_Q\int w_Q\rho_{U_Q}\right)^2
 \lesssim b^{-6}E\sum_\theta m_\theta
                          \int_{\Pi_\theta}|\widehat h_\theta|^2 .
\end{equation}
Indeed the sum before squaring is
$b^{-2}\sum_\theta\int |g_\theta|^2(\kappa*h_\theta)$, and
$\|\widehat\kappa\|_\infty\lesssim1$ while
$b^{-4}\sum_\theta m_\theta^{-1}\|g_\theta\|_4^4
\lesssim b^{-2}\sum_\theta\|g_\theta\|_2^2\lesssim b^{-6}E$.

Use dyadic bands $M\asymp 1+N^2|\xi|$ with $1\le M\le N$,
enlarging the last band by a fixed factor. On $2\Pi_\theta$ this
puts $(\xi,\eta)$ in a square $B_M$ of side $O(M/N^2)$ about
the origin, and at any given frequency the centers lie in an
interval of length $O(1/M)$. We claim
\[
 \sum_\theta m_\theta\int_{\Pi_\theta}|\widehat h_\theta|^2
 \lesssim A\sum_M\int_{B_M}
 \left(\frac{|\widehat w|^2}M+
       \sum_{Q<M}\frac{|\widehat w_Q|^2}Q\right).
\]
For $M\le T_\theta$ the bands together cut out a centered
parallelogram in $\Pi_\theta$. Apply \eqref{fourierball} to replace
$h_\theta$ by $w$ on its double. Only $T_\theta\gtrsim M$
now contribute in band $M$, with total mass $O(A/M)$ by
\eqref{frosttrunc}. For $M>T_\theta=T$ use
$|\widehat h_\theta|^2\lesssim
\sum_{Q\le T}(T/Q)^{1/2}|\widehat w_Q|^2$ by Cauchy--Schwarz.
The total mass for fixed $T$ is $O(A/T)$ by \eqref{frosttrunc},
and $\sum_{T:\,Q\le T<M}(T/Q)^{1/2} A/T\lesssim A/Q$
for fixed $Q$, proving the claim.

Use \eqref{fourierball} and \eqref{frostmean}, enlarging each
physical square to side $N^2/M$ at bounded cost. The right side is
\[
 \lesssim A a^2b^4\sum_M
 \left(\frac{\log N+M}{M}\|w\|_1+\sum_{Q<M}\|w_Q\|_1\right)
 \lesssim A (\log N) a^2b^4\|w\|_1.
\]
Substitution in \eqref{frostdual} gives
$\|w\|_1\lesssim A^3(a/b)^2 (\log N)E\lesssim 2^{-d} (\log N)E$.
\end{proof}

\section{Proof of Proposition~\ref{mixedprop}}\label{finish}

\begin{proof}
Write $H=\log_2 N$. As in Lemma~\ref{lightpair} we may assume
$H\ge d$ and $d$ sufficiently large. With $\tau$ as in
Lemma~\ref{barrier}, fix an even integer $K$ so large that
$\tau^3(K/2)^{1+\tau}\ge192K$.
Choose $\epsilon$ as in Lemma~\ref{lightpair} with
$K\epsilon<10^{-4}$, and set $X=\lfloor\epsilon d\rfloor$.
Call a cell light if its mass in the original family is at most
$2^{-X}$, and heavy otherwise. For each $j$ there are at most
$2^X$ heavy cells on either side.

\emph{Alternating the two sides.}
Start with $j_0=1000X$ and double the index until
$J=\min\{\lfloor H/(4K)\rfloor,2^{6X}\}$, shortening the last
step if necessary. First split $G$ using the intervals in $\mathcal I_{j_0}$.
Its light part times all of $F$ satisfies \eqref{mixedtarget}
by Lemma~\ref{lightpair}. The remaining product has one factor
supported on heavy cells in $\mathcal I_{j_0}$.

At each step $j\to j'\le2j$, let $V$ be the factor supported
on heavy cells in $\mathcal I_j$. Split the opposite factor into its
light and heavy parts $U$ and $W$ using the intervals in $\mathcal I_{j'}$. Set aside $UV$
and continue with $VW$, switching sides since $W$ is now
supported on heavy cells in $\mathcal I_{j'}$. This produces $O(1+X)$
products. In the last remainder split the factor on heavy cells
in $\mathcal I_J$ into at most $2^X$ sums. Apply \eqref{rtmixed}
to each and use the triangle inequality in $L^3$ to bound its
cubic integral by
\[
 C E\,2^{3X}(H/J)2^{-dJ/(8H)}\lesssim (\log N)E\,2^{-X}.
\]
Indeed either $J=2^{6X}$ or $J/H\ge1/(8K)$.

\emph{A single step.}
In each product $UV$ set aside above, $V$ occupies at most $2^X$
cells in $\mathcal I_j$ and every cell in $\mathcal I_{2j}$ on the $U$ side
has mass at most $2^{-X}$. We use the large value estimate on
$U$ before splitting $V$ into cells.
Apply Lemma~\ref{barrier} to $U$ with $m=2j$ and $q=d/2$.
For the removed sum $U_0$ use \eqref{delete} at $T=b2^{d/4}$,
valid for either amplitude. Cauchy--Schwarz and \eqref{sharpweak}
for the whole sum $V$ on $\{|U_0|\ge T/4\}$, and \eqref{rtbilin}
on its complement, give $\int |U_0V|^3\lesssim (\log N)E2^{-cX}$.
On the remaining centers \eqref{barstop} at $k=K/2$ gives
\[
 x_{Kj}\ge\min\{4Kj/5,\tau^3(K/2)^{1+\tau}X,2d/5\}
 \ge192KX .
\]
Since $4Kj\le H$ and $192KX\le d$, apply \eqref{condtail}
with $192X$ in place of $X$ against each cell of $V$ separately.
The total cubic integral is $O((\log N)E2^{3X-8X})$.

Summing the $O(1+X)$ terms by the triangle inequality costs
a polynomial in $X$, absorbed by decreasing the exponent.
This proves \eqref{mixedtarget} since $X=\lfloor\epsilon d\rfloor$.
\end{proof}

\appendix
\section{Counting triples on the parabola}\label{counting}

Write $|A|_r$ for the covering number by cubes of side $r$.
For fixed Frostman exponent, Orponen \cite[Theorem~1.1]{Orp}
proved a gain in the sixth moment. We need a fixed power of $R$
even as $p\to0$. The bisection at the end is inspired by
Guth, Katz and Zahl \cite[Section~4]{GKZpivot}.

\begin{proof}[Proof of Lemma~\ref{porousbroad}]
For $|x-y|\ge a/2$, either $v(x)+v(y)$ or $v(x)-v(y)$
known to $O(t)$ determines $x,y$ up to interchange to $O(t/a)$,
by $(x-y)^2=2(x^2+y^2)-(x+y)^2$ and $x^2-y^2=(x-y)(x+y)$.
Once $x$ is fixed, $y$ is determined to $O(t)$. The multiplicity at resolution $t$
is $O(RD(t/a)^p)=O(D^5)$ by \eqref{porouscount} if $R=t^{-p}$,
and $O(1/a)=O(D^5)$ by $t$-separation if $p=4/5$. Here
$a\ge t$ since $D\le t^{-p\lambda}$.
This proves the pair estimate by Cauchy--Schwarz.

Normalize $\sum b_i^2=1$. Triples with a $b_i^2>D^8/R$ have
multiplicity $O(RD^{-8}D^5)$ by fixing such an entry. Treat these
by Cauchy--Schwarz and the others by $b_I\le(D^8/R)^{3/2}$.
The two classes can be separated by summing squared total weights
over grid cells of side $C_2t$, with boundedly many neighbors.
It suffices to bound the number of unweighted triple coincidences
at resolution $C_3t$ by $O(R^4D^{-30})$ for fixed $C_3$.

\emph{The dense case.}
If $R>t^{-4/5}$, put
$\sigma=R^{-2}\sum_{I\in\mathcal A_2}\delta_{V_I}$.
Inverting pair sums at scale $r\ge t$ and using \eqref{porouscount}
gives $\sigma(B(z,r))\lesssim D^2(r/a)^{8/5}$.
Thus, by a Gaussian cutoff,
$\int_{|\xi|\le P}|\widehat\sigma|^2\lesssim D^4a^{-8/5}P^{2/5}$
for $1\le P\le t^{-1}$.
Let $\nu$ be arc length on $v([0,4))$. For a nonnegative Schwartz
function $\phi$ with Fourier support in the unit ball,
positive on $B(0,C_3+10)$, the indicator of the $C_3t$-neighborhood
of the arc is bounded by $Ct\nu*(t^{-2}\phi(\cdot/t))$.
Convolving with $\sigma*\widetilde\sigma$, where
$\widetilde\sigma(E)=\sigma(-E)$, gives the bound
$Ct\int_{|\xi|\le1/t}|\widehat\sigma|^2|\widehat\nu|
\lesssim tD^4a^{-8/5}$ by van der Corput and dyadic summation.
Fixing the fifth parameter leaves $O(1)$ choices of the sixth
for each admissible pair of pairs. The count is therefore at most
$CR^4(RD)tD^4a^{-8/5}\lesssim R^4D^{-30}$ since $a\ge D^{-5}$
and $tR\le D^{-1000}$.

\emph{Small sumsets.}
Suppose no sufficiently small $\lambda$ works when $R=t^{-p}$.
Taking $\lambda\to0$ we obtain examples with $R\to\infty$,
$C+C_3+D=R^{o(1)}$ and $\ge R^{4-o(1)}$ triple coincidences.
Indeed for each failing $\lambda$ the ratio to $R^4D^{-30}$ is
unbounded with $C,C_3$ fixed, so we may take $R$ arbitrarily large.
Write $X\preceq Y$ if $X\le R^{o(1)}Y$, and $X\sim_*Y$ if also
$Y\preceq X$.

Put $A=\{x_i\}$, $q(x)=\lfloor v(x)/t\rfloor$ and $U=q(A)+q(A)$.
From each coincidence choose one entry $x$ of the first triple and
one entry $y$ of the second with $|x-y|\ge a/2$. The remaining
pair sums $u,u'\in U$ satisfy $u-u'=q(y)-q(x)+O(1+C_3)$.
Each $(u,u')$ comes from $\preceq1$ coincidences by the initial
multiplicity bound for the two sums and the difference.
Thus $\succeq R^4$ pairs in $U^2$ give $\preceq R^2$ differences.
Cauchy--Schwarz gives additive energy $\succeq R^6$ for $U$.

Since $\#U\preceq R^2$, the Balog--Szemer\'edi--Gowers theorem
\cite[Theorem~1.2]{RS} gives $U'\subset U$ with
$\#U'\sim_*R^2$ and $\#(U'-U')\preceq R^2$.
Some translate of $U'$ thus contains $q(A')$ for
$A'\subset A$ of size $\sim_* R$, by fixing the first summand.
Pl\"unnecke--Ruzsa \cite[Theorem~1.2]{Petridis} and undoing
the rounding give $|jZ-kZ|_t\preceq R^2$ for $Z=v(A')$ and
fixed $j,k\ge0$.

\emph{Tangent directions.}
Put $s=\sqrt t$. By dyadic pigeonholing and retaining one parity
of the grid, choose $n$ nonadjacent cells of length $s$ each
containing between $m$ and $2m$ points of $A'$, with $nm\sim_*R$.
The interval bound gives $m\preceq\sqrt R$. For the converse put
\[
 F(X)=\psi(tX)\sum_{x\ \mathrm{retained}}e^{2\pi i v(x)\cdot X},
\]
where $\psi$ is Schwartz with compact Fourier support and $\psi(0)=1$.
Group the terms by cell. Since $s^2=t$, these $n$ sums satisfy
\eqref{supports} at scale $s$ with fixed enlarged constants.
We have $A_\infty(F)^2\lesssim nm^2$ and $A_2(F)^2\lesssim nmt^{-2}$
by $t$-separation. Since $|3Z|_t\preceq R^2$, Fourier inversion
and \eqref{oneheight} give, with loss $\log(2n)=R^{o(1)}$ since
the layer cake integral stops at $\sqrt n\,A_\infty(F)$,
\[
 R^6\preceq |F(0)|^6\le |\supp\widehat{F^3}|\,\|F\|_6^6
 \preceq R^2t^2(nm^2)^2 nmt^{-2}\sim_* R^5m^2.
\]
Thus $m\sim_* n\sim_* s^{-p}=\sqrt R$.

Let $C$ consist of the leftmost retained point $x$ in each cell,
and let $D_x$ consist of $(u-x)/s$ for all retained points $u$
of that cell. Both $C$ and each $D_x$ are $s$-separated with
$\preceq mr^p$ points per interval of length $r\ge s$, by
\eqref{porouscount} at scales $r$ and $sr$, respectively, dividing
by $m$ in the first case. The outer quarters of $C$ are separated
by a distance $r_0$ with $r_0^p\sim_*1$. Their pair sums on the parabola
therefore have multiplicity $\preceq1$ at scale $s$ by the initial
pair argument. Thus $|v(C)+v(C)|_s\succeq R$.

Put $W=\bigcup_{x\in C}(1,2x)D_x$. Then $|kW-kW|_s\preceq m^2$
for fixed $k$. Indeed $s(kW-kW)$ has diameter $O_k(s)$ and lies
within $O_k(t)$ of $2kZ-2kZ$ by Taylor's formula. Translate by
$\succeq R$ sufficiently separated elements of $v(C)+v(C)$ and
use $|(2k+2)Z-2kZ|_t\preceq R^2$.

\emph{Projections.}
For $y\in C$ put $P_y=\{v/2-yu:(u,v)\in W\}$.
Then $|kP_y-kP_y|_s\preceq m$ for fixed $k$. Indeed choose one
preimage in $kW-kW$ for each point of an $s$-separated subset
and add $(1,2y)D_y$ in the kernel. This gives $\gtrsim m$ points
per preimage at resolution $s$ inside $(k+1)W-(k+1)W$.

Let $y,z$ be a closest pair of the three quartiles of $C$.
Let $x$ range over the outer quarter beyond the remaining quartile.
Then $|x-y|\asymp |x-z|\ge |y-z|$ and $|y-z|^p\sim_*1$.
Fix one such $x_0$. Put $P=P_y$, $Q=\gamma P_z$ with
$\gamma=(x_0-y)/(x_0-z)$. Thus
\[
 H_x=(x-y)D_x\subset P,\quad c(x)=\gamma\frac{x-z}{x-y},
 \quad c(x)H_x\subset Q,\quad c(x_0)=1.
\]
The interval bound on $D_x$ gives $|H_x|_s\sim_*m$.
For any fixed $k$ we claim
\begin{equation}\label{app:linear}
 \left|Q+\sum_{i=1}^k\epsilon_i c(x_i)P\right|_s\preceq m,
 \qquad \epsilon_i\in\{-1,1\}.
\end{equation}
Again take one preimage in $Q\times P^k$ per point of an
$s$-separated subset and add the kernel vectors
$(-\sum_i\epsilon_i c(x_i)u_i,u_1,\ldots,u_k)$, $u_i\in H_{x_i}$.
Each preimage gives $\sim_*m^k$ points at resolution $s$.
The first coordinate lies in $(k+1)Q-kQ$ and the others in $P+P$,
so the total covering number is $\preceq m^{k+1}$.

We next place an affine copy of many of the $c(x)$ within $O(s)$
of $P$. For each $x$, the pairs
$(u,c(x)u-v)$ with $u\in H_x$, $v\in H_{x_0}$ occupy
$\sim_*m^2$ grid squares of side $s$ in $P\times(Q-Q)$.
Here we may restrict $u$ to the image of the upper half of $D_x$,
where $|u|^p\sim_*1$ by the interval bound.
Since $|P\times(Q-Q)|_s\preceq m^2$, some square centered at
$(d,e)$ occurs for a set $C'$ of $\sim_*m$ indices $x$.
Thus each point of $B=\{dc(x)-e:x\in C'\}$ lies within $O(s)$
of $P$. Since $|d|^p\sim_*1$ and $|c'(x)|\gtrsim|y-z|$, the
uniform probability measure $\mu$ on $B$ satisfies
$\mu(J)\preceq |J|^p$ for $|J|\ge s$.

\emph{Directions of segments.}
Let $(U,V)$ be the difference of two independent points of law
$\mu\times\mu$. Put $h=s^{1/16}$ and let $r$ be the least number
such that for every $w\in[0,1]$,
\begin{equation}\label{app:angle}
 \Pr\{|U|\ge h,\ |V-wU|\le r|U|\}\ge m^{-17/16}.
\end{equation}
Taking $V=0$ gives $r\le1$, since $\Pr(V=0)=1/\#B$ and
$\Pr(|U|<h)\preceq h^p\sim_*m^{-1/16}$.

Write $2w=j+u$ with $j\in\{0,1\}$ and $u\in[0,1]$.
By \eqref{app:angle} at $u$ choose a difference $(l,b)$
with $l\ge h$ and $|b-ul|\le rl$. Put $L(X,Y)=2lY-(b+jl)X$.
Since $l,b\in B-B$, both coefficients are $d$ times signed sums
of at most four $c(x)$. Thus $|L(B\times B)+dQ|_s\preceq m$
by \eqref{app:linear}. As $|b|\le2l$, the image has diameter $O(l)$.
The interval bound on $D_{x_0}$ gives $\succeq l^{-p}$ points
of $dH_{x_0}\subset dQ$ separated by a sufficiently large multiple
of $l$. Translating the image by these points gives
$|L(B\times B)|_s\preceq ml^p$.

Cauchy--Schwarz gives $\Pr(|L(U,V)|\le s)\succeq (ml^p)^{-1}$.
The part with $|U|<h$ costs $\preceq h^p(s/l)^p$ by conditioning
on $U$. Since $h^p\sim_*m^{-1/16}$, the remaining probability
exceeds $m^{-17/16}$. On this event,
\[
 |V-wU|\le \frac{|L(U,V)|+|b-ul|\,|U|}{2l}
 \le \big(r/2+s/(2h^2)\big)|U|.
\]
Thus \eqref{app:angle} holds with $r/2+s/(2h^2)$ in place of $r$,
so $r\le s/h^2$. Integrating \eqref{app:angle} in $w$ gives
$m^{-17/16}\le 2r\le 2s^{7/8}$, impossible since $m\sim_*s^{-p}$
and $17p/16\le17/20<7/8$.
\end{proof}

\end{document}